\documentclass[11pt,twoside]{article}
\usepackage{amssymb,amsmath,amsfonts,amsthm,mathrsfs,microtype,xcolor}
\definecolor{brblue}{RGB}{23,49,150}
\usepackage[bookmarksnumbered,colorlinks,linkcolor=brblue,citecolor=brblue,urlcolor=brblue]{hyperref}
\hypersetup{pdftitle={Sharp Sobolev Estimates for Maximal Spectral Multipliers on Closed Manifolds},pdfauthor={Jiecheng Chen, Dashan Fan, Shengrui Lin, Yuhe Yang}}
\allowdisplaybreaks[2]\numberwithin{equation}{section}
\newtheorem{thm}{Theorem}[section]
\newtheorem{lem}[thm]{Lemma}
\newtheorem{prop}[thm]{Proposition}
\newtheorem{cor}[thm]{Corollary}
\theoremstyle{definition}
\newtheorem{rem}[thm]{Remark}
\newcommand{\R}{\mathbb R}
\newcommand{\Z}{\mathbb Z}
\newcommand{\T}{\mathbb T}
\newcommand{\one}{\mathbf 1}
\newcommand{\dd}{\,d}
\newcommand{\wh}{\widehat}
\newcommand{\ip}[2]{\langle #1,#2\rangle}
\newcommand{\eps}{\varepsilon}
\newcommand{\supp}{\operatorname{supp}}
\newcommand{\cM}{\mathcal M}
\newcommand{\HL}{\mathcal M_{\rm HL}}
\newcommand{\cH}{\mathscr H}
\newcommand{\cA}{\mathcal A}
\newcommand{\norm}[2]{\lVert #1\rVert_{#2}}
\newcommand{\Sob}[2]{\norm{#1}{H^{#2}(\R)}}
\newcommand{\weak}[1]{\norm{#1}{L^{1,\infty}(M)}}
\newcommand{\Lp}[2]{\norm{#1}{L^{#2}(M)}}
\newcommand{\diam}{\operatorname{diam}}
\newcommand{\inj}{\operatorname{inj}}
\newcommand{\me}{m_{\mathrm e}}
\newcommand{\la}{\langle}
\newcommand{\ra}{\rangle}
\begin{document}
\baselineskip=15pt
\lefthyphenmin=3 \righthyphenmin=3
\arraycolsep=2pt
\title{\bfseries\Large Sharp Sobolev Estimates for Maximal Spectral Multipliers\\[0.15em] on Closed Manifolds}
\newcommand{\authorblock}{%
 \begin{minipage}{\textwidth}\centering
 {\large\bfseries
 Jiecheng Chen\textsuperscript{1}\qquad
 Dashan Fan\textsuperscript{1,2}\qquad
 Shengrui Lin\textsuperscript{1}\qquad
 Yuhe Yang\textsuperscript{1,\ensuremath{\ast}}\par}
 \vspace{0.8em}\small
 \textsuperscript{1}\,School of Mathematical Sciences,
 Zhejiang Normal University, Jinhua 321004, China\par
 \vspace{0.25em}
 \textsuperscript{2}\,Department of Mathematical Sciences,
 University of Wisconsin--Milwaukee,\\
 Milwaukee, WI 53211, USA\par
 \vspace{0.65em}
 \renewcommand{\arraystretch}{1.12}%
 \begin{tabular}{@{}l@{\enspace}l@{\qquad}l@{\enspace}l@{}}
 \textit{J. Chen} &
 \href{mailto:jcchen@zjnu.edu.cn}{\nolinkurl{jcchen@zjnu.edu.cn}} &
 \textit{D. Fan} &
 \href{mailto:fan@uwm.edu}{\nolinkurl{fan@uwm.edu}}\\
 \textit{S. Lin} &
 \href{mailto:linshengrui@zjnu.edu.cn}{\nolinkurl{linshengrui@zjnu.edu.cn}} &
 \textit{Y. Yang} &
 \href{mailto:Yangyh927@163.com}{\nolinkurl{Yangyh927@163.com}}
 \end{tabular}
 \end{minipage}%
}
\author{\authorblock}\date{}
\makeatletter
\def\@maketitle{%
 \begin{center}
 \linespread{1.1}\selectfont
 {\@title\par}%
 \ifx\@author\@empty\else\vskip1.5em{\large\@author\par}\fi
 \end{center}%
}
\makeatother
\begingroup
\hypersetup{urlcolor=black}
\maketitle
\renewcommand{\thefootnote}{\ensuremath{\ast}}%
\footnotetext[1]{Corresponding author.}
\endgroup
\vspace{0.45em}
\begin{center}
\begin{minipage}{15.2cm}\small

\textbf{Abstract}\quad
On every smooth closed Riemannian manifold of dimension $n\ge2$, we prove that
the uniform weak type $(1,1)$ estimate for maximal spectral multipliers
with fixed compact support holds precisely for Sobolev indices $s\ge(n+1)/2$.
For general multipliers, the sharp criterion in terms of rescaled dyadic $H^s$ norms is
$\ell^1$ summability at the critical index; $\ell^q$ summability
with $1<q\le2$ suffices when $s>(n+1)/2$.
The critical summability condition is sharp: a single smooth multiplier
gives a counterexample for every $q>1$.
These estimates yield almost everywhere convergence for $L^1$ data.
\end{minipage}
\end{center}

\section{Introduction}

Let $(M,g)$ be a smooth closed Riemannian manifold of dimension $n\ge2$,
with geodesic distance $d$ and volume measure $\mu$.
We may assume that $M$ is connected by considering its components separately.
Let $P=\sqrt{-\Delta_g}$ and choose a real orthonormal basis
$\{e_j\}_{j\ge0}$ of $L^2(M)$ such that
\[
 Pe_j=\lambda_j e_j,\qquad 0=\lambda_0<\lambda_1\le\lambda_2\le\cdots.
\]
For a bounded continuous function $m:[0,\infty)\to\mathbb C$ and a finite spectral sum $f$, put
\[
 T_{m,R}f=m(P/R)f=\sum_{j\ge0}m(\lambda_j/R)\ip{f}{e_j}e_j,\qquad
 \cM_m f=\sup_{R>0}|T_{m,R}f|.
\]
If $m$ has compact support, the sum is finite for each $R>0$ and the same
definition applies to $f\in L^1(M)$. For compactly supported multipliers
on $\R$, the functional calculus uses only their restriction to $[0,\infty)$.

The problem is to determine the optimal Sobolev index for weak type $(1,1)$
bounds for $\cM_m$, and the optimal summability of the rescaled dyadic
Sobolev norms for symbols of unbounded support.

H\"ormander's theorem \cite{horm} concerns individual Fourier multipliers,
whereas maximal estimates for their dilates were studied in
\cite{car,dt,rubio,see86,see89}. Uniform Mikhlin estimates alone do not imply
maximal boundedness; see \cite{cghs}. For square function estimates and
dyadic summability conditions, see \cite{lrs,ls}.

Spectral multiplier theory on compact manifolds is closely related to
spectral projections and the wave equation; see
\cite{sog87,cs,ss,see91,kim,cosy}. For maxima of $N$ distinct multipliers,
the $\sqrt{\log(1+N)}$ estimates of \cite{ghs,choi} are pertinent, but
maximal estimates over all radii for a single symbol require a different
analysis.

Hebisch \cite{heb} proved weak type $(1,1)$ bounds for maximal
Bochner--Riesz means of order $\delta>n/2$; Zhang \cite{zhang} determined
the sharp range valid on every closed $n$-manifold.
Chen, Lin, Wu and Yan \cite{clwy} obtained weak type $(1,1)$ for general
maximal spectral multipliers under Gaussian and Plancherel assumptions
and a maximal $L^2$ bound. The continuous Plancherel condition is obstructed
by the discrete spectrum: smooth bumps supported in shrinking intervals
about a positive eigenvalue may have vanishing $L^q$ norm ($q<\infty$)
while their spectral multipliers remain a fixed nonzero projection.
Set
\[
 a=\frac{n+1}{2},\qquad b=\frac{n-1}{2},\qquad
 \weak{u}=\sup_{\alpha>0}\alpha\,\mu\{x\in M:|u(x)|>\alpha\}.
\]
For $m\in\mathscr S(\R)$ and $s\ge0$, we use
\[
 \wh m(u)=\int_{\R}e^{-iuv}m(v)\dd v,\qquad
 \Sob{m}{s}^2=\frac1{2\pi}\int_{\R}(1+u^2)^s|\wh m(u)|^2\dd u.
\]
The Fourier transform extends to $L^2(\R)$ by Plancherel, and the latter formula defines the Sobolev norm on $H^s(\R)$.

\begin{thm}\label{th:compact}
Let $(M,g)$ be a smooth closed Riemannian manifold of dimension $n\ge2$, and let $s\ge0$. The estimate
\begin{equation}\label{eq:compact}
 \weak{\cM_m f}\le C_{M,s}\Sob{m}{s}\Lp{f}{1}
\end{equation}
holds for all continuous $m\in H^s(\R)$ supported in $[-2,2]$ and all $f\in L^1(M)$ if and only if
$s\ge a$. Moreover, for $1<p\le\infty$ and $f\in L^p(M)$,
\[
 \Lp{\cM_m f}{p}\lesssim_{M,p}\Sob{m}{a}\Lp{f}{p}.
\]
If $s<a$, no constant $C_{M,s}$ makes \eqref{eq:compact} valid for all
$m\in C_c^\infty((1/2,2))$ and $f\in L^1(M)$.
\end{thm}

By dilation, $[-2,2]$ can be replaced by any fixed interval $[-A,A]$,
$A>0$. No symmetry of $m$ is required.
For general bounded continuous multipliers $m$ on $[0,\infty)$, fix an even function $\chi_0\in C_c^\infty((-2,2))$
equal to one on $[-1,1]$, and choose $\eta\in C_c^\infty((1/2,2))$ such that
$\sum_{k\in\Z}\eta(2^{-k}v)=1$ for $v>0$. Set
\[
 c=m(0),\qquad F=m-c\chi_0,\qquad F_k(v)=\eta(v)F(2^kv)\quad(v>0),
\]
and extend $F_k$ by zero to $v\le0$. For $s\ge0$ and $1\le q\le\infty$ define
\[
 A_{s,q}(m)=|c|+\Big\lVert\big(\Sob{F_k}{s}\big)_{k\in\Z}\Big\rVert_{\ell^q}.
\]
Different choices of $\chi_0$ and $\eta$ give equivalent norms by finite
overlap and smooth localization.

\begin{thm}\label{th:global}
Let $(M,g)$ be a smooth closed Riemannian manifold of dimension $n\ge2$, $s\ge0$ and $1\le q\le2$. The estimate
\begin{equation}\label{eq:global}
 \weak{\cM_m f}\le C_{M,s,q} A_{s,q}(m)\Lp{f}{1}
\end{equation}
holds for all bounded continuous $m$ on $[0,\infty)$ with $A_{s,q}(m)<\infty$ and all $f\in L^1(M)$ if and only if
\[
 \begin{cases}
 s\ge a, & q=1,\\
 s>a, & 1<q\le2.
 \end{cases}
\]
In this range, for $f\in L^p(M)$,
\[
 \Lp{\cM_m f}{p}\lesssim_{M,s,q,p} A_{s,q}(m)\Lp{f}{p}
 \quad(1<p<\infty),
\]
and the estimate also holds for $p=\infty$ when $q=1$.
For each $n\ge2$ there is a bounded smooth multiplier $m$ of unbounded support
such that $A_{a,q}(m)<\infty$ for every $1<q\le\infty$, but $\cM_m$ fails to be
of weak type $(1,1)$ on every closed $n$-manifold.
\end{thm}

We make no assertion for $2<q<\infty$ when $s>a$.
For $q=2$ there is a simple description in logarithmic coordinates. With
$G(u)=F(e^u)$ we have
\begin{equation}\label{eq:log}
 A_{s,2}(m)\asymp |m(0)|+\Sob{G}{s}.
\end{equation}
Thus the global Sobolev condition in the logarithmic variable requires
$s>(n+1)/2$. At equality the loss for finitely many bands can be computed exactly.

\begin{cor}\label{co:bands}
Fix a smooth closed Riemannian manifold $(M,g)$ of dimension $n\ge2$.
For $K\in\mathbb N$, $K\ge1$, and $1\le q\le\infty$, let $C_{K,q}$ be the least constant in
$\weak{\cM_m f}\le C_{K,q}A_{a,q}(m)\Lp{f}{1}$
for all $f\in L^1(M)$ and bounded continuous $m$ on $[0,\infty)$
with $A_{a,q}(m)<\infty$, $m(0)=0$ and at most $K$ nonzero functions $F_k$.
Then $C_{K,q}\asymp_{M,q} K^{1-1/q}$ as $K\to\infty$, with $1/\infty=0$.
\end{cor}

\begin{cor}\label{co:conv}
Let $(M,g)$ be a smooth closed Riemannian manifold of dimension $n\ge2$.
Under the sufficient conditions of Theorem~\ref{th:compact} or
Theorem~\ref{th:global}, for every $f\in L^1(M)$,
\[
 \lim_{R\to\infty}m(P/R)f(x)=m(0)f(x)\qquad\text{for a.e. }x\in M.
\]
For general $m$, approximation by finite spectral sums defines a representative
of $T_{m,R}f(x)$ continuous in $R>0$ for almost every $x$.
\end{cor}

For the Bochner--Riesz symbol $m_\delta^{\mathrm{BR}}(v)=(1-v^2)_+^\delta$,
$\delta>0$, with $m_0^{\mathrm{BR}}=\one_{(-1,1)}$, the asymptotic formula in \cite[(3.1)]{zhang} gives
\[
 m_\delta^{\mathrm{BR}}\in H^s(\R)\quad\Longleftrightarrow\quad s<\delta+\tfrac12
 \qquad(\delta\ge0).
\]
Thus Theorem~\ref{th:compact} recovers $\delta>n/2$.
For this particular family, Zhang \cite{zhang} obtained the sharp range
$\delta\ge5/6$ for $n=2$ and $\delta\ge n/2$ for $n\ge3$ over all closed
manifolds. In contrast, the necessity in Theorem~\ref{th:compact}
holds on each fixed manifold, including surfaces.

At the critical index, summation over dyadic time intervals in the wave
integral may produce a logarithmic loss. Section~\ref{sec:end} removes
this loss by comparing geodesic annuli with Calder\'on--Zygmund cubes,
and treats the supercritical case by Mellin inversion. The sharpness
examples in Section~\ref{sec:sharp} use radii chosen to align the
leading phases of the half-wave kernels.

Throughout, $U\lesssim V$ means $U\le CV$ with a constant independent of the functions and scales, and $U\asymp V$ means $U\lesssim V\lesssim U$. Subscripts indicate additional dependence. We write $\one_E$ for the characteristic function of $E$, $B(x,r)$ for the geodesic ball centered at $x$ with radius $r$, $\diam E$ for the diameter of $E$, and $\inj(M,g)$ for the injectivity radius of $(M,g)$. Our convention is
\[
\ip{f}{g}=\int_M f(x)\overline{g(x)}\dd\mu(x).
\]
For an integral operator $T$, $K_T(x,y)$ denotes its kernel with respect to $\mu$. We denote by $\HL$ the Hardy--Littlewood maximal operator over geodesic balls. All logarithms are natural unless the base is indicated. 

\section{Sufficient conditions for maximal estimates}\label{sec:end}

Fix $0<\tau<\min\{1,\inj(M,g)/32\}$.
For $\zeta\in C_c^\infty(\R)$ even, $\Lambda\ge1$, $l=0,1$ and $L>0$,
the smooth functional calculus \cite[Section~4.3]{sogge} gives
\begin{equation}\label{eq:cut}
 |\nabla_y^l K_{\zeta(P/\Lambda)}(x,y)|
 \lesssim_{L,\zeta}\Lambda^{n+l}(1+\Lambda d(x,y))^{-L}.
\end{equation}
Taking $\zeta=1$ on $[-1,1]$, squaring and integrating in $x$, we obtain
by orthogonality
\begin{equation}\label{eq:weyl}
 \sup_{y\in M}\sum_{\lambda_j\le\Lambda}|\nabla^l e_j(y)|^2
 \lesssim \Lambda^{n+2l}.
\end{equation}
Summing \eqref{eq:cut} over concentric annuli for $R\ge1$ and
using the finite sum over $\lambda_j\le2$ for $R<1$, we get
\[
 \cM_{\chi_0}f\lesssim\HL f.
\]

\begin{lem}\label{le:wave}
Let $\psi\in C_c^\infty((0,\infty))$, $0<h\le1$, $D=d(x,y)$ and
\[
 U_h(t)=e^{-itP}\psi(hP),\qquad W_h(t)=\cos(tP)\psi(hP).
\]
For $0\le t\le\tau$ and every $L>0$,
\begin{equation}\label{eq:wave}
 |K_{U_h(t)}(x,y)|+|K_{W_h(t)}(x,y)|
 \lesssim_{L,\psi} h^{-n}(1+t/h)^{-b}(1+|D-t|/h)^{-L}.
\end{equation}
If $0<d_0\le D\le2d_0<\tau$, then uniformly on this annulus,
\begin{equation}\label{eq:principal}
 K_{U_h(D)}(x,y)=h^{-a} C(x,y)\int_0^\infty\psi(\rho)\rho^b\dd\rho
 +O_{d_0,\psi}(h^{1-a}),
\end{equation}
where $C(x,y)$ is independent of $\psi,h$ and $|C(x,y)|\gtrsim_{d_0}1$.
\end{lem}

\begin{proof}
For $D\le4\tau$ identify $T_yM$ with $\R^n$ by an orthonormal frame and put
$z=\exp_y^{-1}x$. Let $\Theta(x,y)$ be the volume density in these coordinates.
The half-wave parametrix of Canzani and Hanin \cite[Proposition~12]{ch} gives,
after localization,
\begin{equation}\label{eq:param}
\begin{aligned}
 K_{U_h(t)}(x,y)
 &=\frac{h^{-n}\Theta(x,y)^{-1/2}}{(2\pi)^n}
 \int_{\R^n}e^{i(\la z,\xi\ra-t|\xi|)/h}
 \big[\psi(|\xi|)+h A_h(t,x,y,\xi)\big]\dd\xi\\
 &\quad+O(h^\infty).
\end{aligned}
\end{equation}
Here $A_h$ is supported in a fixed annulus in $\xi$ and has uniformly
bounded derivatives of every order.

Indeed,
\[
 U_h(t)=\frac1{2\pi}\int_{\R}\wh\psi(v)e^{-i(t-hv)P}\dd v.
\]
Insert a smooth cutoff in $hv$, equal to one on $[-\tau/2,\tau/2]$ and
supported in $(-\tau,\tau)$. Integration by parts bounds the discarded
multiplier at $\lambda$ by
\[
 C_{B,N}h^N(1+h\lambda)^{-B}\qquad(B,N>0).
\]
Its kernel is $O(h^\infty)$ by \eqref{eq:weyl}.
For the remaining integral, rescale the parametrix frequency by $h^{-1}$
and expand the amplitude in time at $t$. The coefficient of each power
of $hv$ is integrated using
\[
 \frac1{2\pi}\int_{\R}v^j\wh\psi(v)e^{iv|\xi|}\dd v
 =i^{-j}\psi^{(j)}(|\xi|).
\]
Modulo the rapidly decreasing time-cutoff error, the coefficients are
supported in a fixed annulus, and the lower order terms are $O(h)$ there
with all derivatives. After $N$ Taylor terms, integration by parts in $v$
bounds the integrated remainder by
\[
 C_{N,B}h^N(1+|\xi|)^{-B}.
\]
Taking $B>n$ and $N$ arbitrarily large absorbs the factor $h^{-n}$ in
\eqref{eq:param}, so the amplitude may be cut off to the annulus with an
$O(h^\infty)$ kernel error. The smooth part is also $O(h^\infty)$ by
the vanishing moments of $\wh\psi$. The same argument applies for $D>4\tau$,
where the short-time kernel is smooth.

For $D+t\lesssim h$, the absolute value estimate in \eqref{eq:param}
suffices. If $D$ and $t$ are not comparable, integration by parts uses
\[
 |\nabla_\xi(\langle z,\xi\rangle-t|\xi|)|\ge |D-t|\gtrsim D+t.
\]
Otherwise $D\asymp t\gtrsim h$. Write $\xi=\rho\omega$ and let $I_h(\rho)$
be the angular integral
\[
 I_h(\rho)=\int_{\mathbb S^{n-1}}e^{i\rho\langle z,\omega\rangle/h}
 [\psi(\rho)+hA_h(t,x,y,\rho\omega)]\,d\omega.
\]
Stationary phase at $\omega=\pm z/D$ gives, for any integer $N\ge1$,
\[
 I_h(\rho)=(h/D)^b\sum_{\pm}e^{\pm i\rho D/h}
 a_{\pm,N}(\rho)+O_N((h/D)^{b+N}).
\]
All terms have fixed compact radial support in $(0,\infty)$, and
the derivatives of $a_{\pm,N}$ are uniformly bounded. Integration by
parts in $\rho$ in \eqref{eq:param} gives, up to $O(h^\infty)$,
\[
 |K_{U_h(t)}(x,y)|\lesssim h^{-n}(h/D)^b
 \big[(1+|D-t|/h)^{-L}+(1+(D+t)/h)^{-L}+(h/D)^N\big].
\]
Since $|D-t|\lesssim D$, taking $N\ge L$ proves \eqref{eq:wave} for
$U_h(t)$. The expansion with $-t$ gives the corresponding bound for $W_h(t)$.

For $t=D\in[d_0,2d_0]$ the negative branch is $O(h^\infty)$,
while the positive radial phase vanishes. Using the negative definite
angular Hessian and
\[
 (2\pi h/(D\rho))^b \rho^{n-1}=(2\pi h/D)^b\rho^b,
\]
we obtain \eqref{eq:principal} with
\[
 C(x,y)=(2\pi)^{-a}e^{-i\pi(n-1)/4}\Theta(x,y)^{-1/2}D^{-b}.
\]
The next stationary phase term and the term containing $hA_h$ are both
$O_{d_0,\psi}(h^{1-a})$.
\end{proof}

Fix a real function $\psi\in C_c^\infty((1/4,8))$ equal to one on $[1/2,4]$.
For $h=2^{-j}$, $j=0,1,\ldots$, set
\[
 V_h f(x)=\left(\int_0^\tau(1+t/h)^{-2a}|W_h(t)f(x)|^2\frac{\dd t}{h}\right)^{1/2},
 \qquad Vf(x)=\sup_{j\ge0} V_{2^{-j}}f(x).
\]

\begin{lem}\label{le:square}
For every $f\in L^1(M)$, $\weak{Vf}\lesssim\Lp{f}{1}$.
\end{lem}

\begin{proof}
Fix $h=2^{-j}$, $j\in\Z_{\ge0}$, and $L>n+2$. If $t<h$ or $D=d(x,y)\notin[t/2,2t]$, the bound
in Lemma~\ref{le:wave} is majorized by $C_Lh^{-n}(1+D/h)^{-L}$.
This part contributes at most $C\HL f(x)$ to $V_h f(x)$.
For $r=2^\nu h\le\tau$, $\nu\in\Z_{\ge0}$, let
\[
 E_r(x)=\{y:r/2\le d(x,y)\le4r\},\qquad
 k_t(y)=(1+|d(x,y)-t|/h)^{-L}.
\]
Since $a+b=n$, for $r\le t<2r$,
\[
 h^{-2n}(1+t/h)^{-2a-2b}\le r^{-2n}.
\]
Hence
\begin{equation}\label{eq:rings}
 (V_h f(x))^2\lesssim(\HL f(x))^2+
 \sum_r r^{-2n}\int_r^{2r}
 \left(\int_{E_r(x)}k_t(y)|f(y)|\dd\mu(y)\right)^2\frac{\dd t}{h}.
\end{equation}
All sums in $r$ are over these dyadic scales; the last time interval is extended to $2r$ in this majorant.
A direct estimate yields no decay in $r$; the following weighted
argument supplies the required gain.

The desired distributional estimate is trivial if
$0<\alpha\le\Lp{f}{1}/\mu(M)$. Otherwise take the disjoint maximal dyadic
cubes $Q$ at height $\alpha$ in a system as in \cite{hk}. Then
\[
 \int_Q |f|\dd\mu\lesssim\alpha\mu(Q),\qquad
 \sum_Q\mu(Q)\le\alpha^{-1}\Lp{f}{1},\qquad
 |f|\le\alpha\quad\text{a.e. on } M\setminus\bigcup_Q Q.
\]
Put $\ell_Q=\diam Q$, choose $y_Q\in Q$ and set
\[
 \ell(y)=\sum_Q\ell_Q\one_Q(y),\qquad
 \Omega_\alpha=\bigcup_Q B(y_Q,20\ell_Q).
\]
The ball inclusions for dyadic cubes imply
\[
 \mu(\Omega_\alpha)\lesssim\alpha^{-1}\Lp{f}{1},
 \qquad \ell(y)\le d(x,y)/10\quad(x\notin\Omega_\alpha).
\]
Fix $x\notin\Omega_\alpha$. For $r\le t\le2r$ put $w(y)=((h+\ell(y))/r)^{1/2}$. We claim that
\begin{equation}\label{eq:weight}
 \int_{E_r(x)} k_t(y)w(y)^{-1}|f(y)|\dd\mu(y)\lesssim\alpha r^n .
\end{equation}
For $i\in\Z_{\ge0}$ put
\[
 S_i=E_r(x)\cap\{y:|d(x,y)-t|\le2^ih\}.
\]
Let $G_h=\{y:\ell(y)\le h\}$ and, for $\rho=2^\kappa h$, $\kappa\in\Z_{\ge1}$,
let $G_\rho=\{y:\rho/2<\ell(y)\le\rho\}$.
If $Q$ meets $S_i$, then $\ell_Q\le2r/5$. Hence only $h\le\rho\le r$
occur, and the relevant cubes in $G_\rho$ are contained in
\[
 B(x,5r)\cap\{z:|d(x,z)-t|\le 2^ih+\rho\}.
\]
By disjointness, the bounds on $|f|$ and its averages, and geodesic polar
coordinates,
\[
 \int_{S_i\cap G_\rho}|f|\dd\mu\lesssim\alpha r^{n-1}(2^ih+\rho).
\]
For $\rho=h$, the contribution of the good part is included separately:
\[
 \int_{S_i\cap G_h}|f|\dd\mu
 \le\alpha\mu(S_i)+
 \sum_{\substack{\ell_Q\le h\\ Q\cap S_i\ne\emptyset}}\int_Q|f|\dd\mu
 \lesssim\alpha r^{n-1}(2^ih+h).
\]
The same bounds hold when $2^ih>r$ by the volume estimate for $B(x,5r)$.
Since $w^{-1}\lesssim(r/\rho)^{1/2}$ on $G_\rho$, summing over dyadic $\rho$ (including $\rho=h$) gives
\begin{align*}
 \int_{S_i}w^{-1}|f|\dd\mu
 &\lesssim\alpha r^{n-1/2}
 \left(2^ih\sum_{h\le\rho\le r}\rho^{-1/2}+\sum_{h\le\rho\le r}\rho^{1/2}\right)\\
 &\lesssim\alpha r^{n-1/2}(2^ih^{1/2}+r^{1/2})
 \lesssim\alpha r^n(1+2^i).
\end{align*}
Now \eqref{eq:weight} follows from
$k_t\one_{E_r(x)}\lesssim_L\sum_{i\ge0}2^{-iL}\one_{S_i}$.

Apply Cauchy--Schwarz with weights $w^{-1}$ and $w$ to the measure
$k_t|f|\dd\mu$ in \eqref{eq:rings}. By \eqref{eq:weight} and
$\int_r^{2r}k_t(y)\dd t/h\lesssim1$, the sum in \eqref{eq:rings} is bounded by
\begin{align*}
 C\alpha\sum_r r^{-n}\int_{E_r(x)}
 \left[\left(\frac hr\right)^{1/2}+\left(\frac{\ell(y)}r\right)^{1/2}\right]
 |f(y)|\dd\mu(y)
 \lesssim\alpha\big(\HL f(x)+J_\alpha f(x)\big),
\end{align*}
where
\[
 J_\alpha f(x)=\int_{\{y:\,0<\ell(y)\le d(x,y)\}}
 \frac{\ell(y)^{1/2}}{d(x,y)^{n+1/2}}|f(y)|\dd\mu(y).
\]
Here $\sum_r(h/r)^{1/2}\lesssim1$, and each pair $(x,y)$ lies in
only boundedly many of the annuli. For $\ell(y)>0$,
\[
 \int_{d(x,y)\ge\ell(y)}
 \frac{\ell(y)^{1/2}}{d(x,y)^{n+1/2}}\dd\mu(x)
 \lesssim\sum_{\nu\ge0}2^{-\nu/2}\lesssim1.
\]
Consequently $\Lp{J_\alpha f}{1}\lesssim\Lp{f}{1}$ by Tonelli's theorem.
The estimate
\[
 (V f)^2\lesssim(\HL f)^2+\alpha(\HL f+J_\alpha f)
 \qquad\text{on }M\setminus\Omega_\alpha
\]
and the weak type $(1,1)$ bound for $\HL$ give
\[
 \mu\{Vf>\alpha\}\lesssim
 \mu(\Omega_\alpha)+\alpha^{-1}
 \big(\Lp{f}{1}+\Lp{J_\alpha f}{1}\big)
 \lesssim\alpha^{-1}\Lp{f}{1}.
\]
\end{proof}

\begin{prop}\label{pr:ann}
Let $m\in H^a(\R)$ be continuous and supported in $[1/2,2]$. For each $f\in L^1(M)$
there is a nonnegative function $B_m f$ such that
\begin{equation}\label{eq:split}
 \cM_m f\lesssim \Sob{m}{a}Vf+B_m f,\qquad
 \Lp{B_m f}{2}\lesssim\Sob{m}{a}\Lp{f}{1}.
\end{equation}
Moreover, $\Lp{\cM_m f}{\infty}\lesssim\Sob{m}{a}\Lp{f}{\infty}$.
\end{prop}

\begin{proof}
Let $\me(v)=m(|v|)$. Then
\[
 \Sob{\me}{a}\le2\Sob{m}{a},\qquad \wh{\me}\in L^1(\R).
\]
For dyadic $\Lambda\ge1$, put $h=\Lambda^{-1}$.
If $\Lambda\le R<2\Lambda$, the cutoff $\psi(h\lambda)$ equals one
on the support of $m(\lambda/R)$ for $\lambda\ge0$. Thus
\begin{equation}\label{eq:cos}
 m(P/R)f=\frac R\pi\int_0^\infty\wh{\me}(Rt)W_h(t)f\dd t.
\end{equation}
By Cauchy--Schwarz and $R\asymp h^{-1}$,
\[
 \left|R\int_0^\tau\wh{\me}(Rt)W_h(t)f\dd t\right|
 \lesssim\Sob{m}{a}V_h f .
\]
For $T=2^j\tau$, $j\ge0$, put
\[
 A_{\Lambda,T}^2=\int_{\Lambda T}^{4\Lambda T}u^{2a}|\wh{\me}(u)|^2\dd u,\qquad
 B_{\Lambda,T}f=\sup_{\Lambda\le R<2\Lambda}
 \left|R\int_T^{2T}\wh{\me}(Rt)W_h(t)f\dd t\right|.
\]
Changing variables $u=Rt$ in the first Cauchy--Schwarz factor yields
\[
 B_{\Lambda,T}f\lesssim A_{\Lambda,T}(\Lambda T)^{-a}
 \left(\Lambda\int_T^{2T}|W_h(t)f|^2\dd t\right)^{1/2}.
\]
By orthogonality and \eqref{eq:weyl},
\[
 \sup_{t,y}\Lp{K_{W_h(t)}(\cdot,y)}{2}\lesssim\Lambda^{n/2}.
\]
Hence
\[
 \Lp{B_{\Lambda,T}f}{2}\lesssim
 A_{\Lambda,T}(\Lambda T)^{1/2-a}\Lambda^{n/2}\Lp{f}{1}
 = A_{\Lambda,T}T^{-n/2}\Lp{f}{1}.
\]
The intervals $[\Lambda T,4\Lambda T]$ have bounded overlap for fixed $T$:
\[
 \sum_\Lambda A_{\Lambda,T}^2\lesssim\Sob{m}{a}^2.
\]
Consequently,
\[
 \Lp{\sup_\Lambda\sum_T B_{\Lambda,T}f}{2}
 \le\sum_T\left(\sum_\Lambda\Lp{B_{\Lambda,T}f}{2}^2\right)^{1/2}
 \lesssim_\tau\Sob{m}{a}\Lp{f}{1}.
\]
Define
\[
 B_m f=\sup_\Lambda\sum_T B_{\Lambda,T}f+
 \sup_{0<R<1}|m(P/R)f|.
\]
The second term involves only $\lambda_j\le2$ and
$\norm{m}{L^\infty(\R)}\lesssim\Sob{m}{a}$. This proves \eqref{eq:split}.

For the $L^\infty(M)$ estimate, integration of \eqref{eq:wave} in polar
coordinates, and the row $L^2(M)$ estimate for long times, give
\[
 \norm{W_h(t)}{L^\infty(M)\to L^\infty(M)}
 \lesssim
 \begin{cases}
 (1+t/h)^b,&0\le t\le\tau,\\
 h^{-n/2},&t>\tau.
 \end{cases}
\]
Apply Cauchy--Schwarz to \eqref{eq:cos} using
\[
 \int_0^\tau(1+t/h)^{-2}\frac{\dd t}h+
 h^{-n}\int_\tau^\infty(1+t/h)^{-n-1}\frac{\dd t}h\lesssim_\tau1.
\]
The finite spectral sum for $R<1$ satisfies the same $L^\infty(M)$ estimate.
\end{proof}

\begin{proof}[Endpoint estimates in Theorems~\ref{th:compact} and~\ref{th:global}]
Let $A_{a,1}(m)<\infty$. Since
$F(v)=\sum_k F_k(2^{-k}v)$ for $v\ge0$, Proposition~\ref{pr:ann} applied at
the radii $2^kR$ gives, for finite spectral sums,
\[
 \cM_m f\lesssim |c|\HL f+
 \left(\sum_k\Sob{F_k}{a}\right)Vf+\sum_k B_{F_k}f .
\]
The operator $V$ is the same for every $k$, and
\[
 \Lp{\sum_k B_{F_k}f}{2}
 \lesssim\sum_k\Sob{F_k}{a}\Lp{f}{1}.
\]
By Lemma~\ref{le:square} and $L^2(M)\subset L^1(M)$,
\[
 \weak{\cM_m f}\lesssim A_{a,1}(m)\Lp{f}{1}.
\]
This is \eqref{eq:global} at $s=a$, $q=1$, without summing weak $L^1$
quasi-norms. The $L^\infty(M)$ estimate follows similarly from
Proposition~\ref{pr:ann}.

It remains to show that, for $\supp m\subset[-2,2]$,
\begin{equation}\label{eq:zero}
 A_{a,1}(m)\lesssim\Sob{m}{a}.
\end{equation}
Set $F=m-m(0)\chi_0$ on $\R$. By Sobolev embedding,
\[
 F(0)=0,\qquad \Sob{F}{a}\lesssim\Sob{m}{a}.
\]
For $k\le0$ put $\eps=2^k$, fix $0<\theta<\min\{1,a-1/2\}$, and split
\[
 \wh{F^{\rm lo}}=\one_{\{|\xi|\le\eps^{-1}\}}\wh F,\qquad
 \wh{F^{\rm hi}}=\one_{\{|\xi|>\eps^{-1}\}}\wh F.
\]
Scaling and Cauchy--Schwarz give
\begin{align*}
 \Sob{F^{\rm hi}(\eps\,\cdot)}{a}^2
 &=\frac1{2\pi\eps}\int_{|\xi|>\eps^{-1}}
 (1+\eps^2\xi^2)^a|\wh F(\xi)|^2\dd\xi
 \lesssim\eps^{2a-1}\Sob{F}{a}^2,\\
 |F^{\rm hi}(0)|&\lesssim\eps^{a-1/2}\Sob{F}{a}.
\end{align*}
For $\eps|\xi|\le1$ and integral $l>a$,
\[
 \norm{\eta(\cdot)(e^{i\eps\,\cdot\,\xi}-1)}{C^l(\R)}
 \lesssim_l(\eps|\xi|)^\theta.
\]
Minkowski's inequality yields
\[
 \Sob{\eta(\cdot)[F^{\rm lo}(\eps\,\cdot)-F^{\rm lo}(0)]}{a}
 \lesssim \eps^\theta\int_\R|\xi|^\theta|\wh F(\xi)|\dd\xi
 \lesssim\eps^\theta\Sob{F}{a}.
\]
Since $F^{\rm lo}(0)=-F^{\rm hi}(0)$,
\[
 \Sob{F_k}{a}\lesssim2^{k\theta}\Sob{F}{a}\qquad(k\le0).
\]
By the support of $F$ and smooth localization,
\[
 F_k=0\quad(k\ge2),\qquad \Sob{F_1}{a}\lesssim\Sob{F}{a}.
\]
Summing the dyadic norms proves \eqref{eq:zero} and \eqref{eq:compact}
at $s=a$; the case $s\ge a$ follows by inclusion.
\end{proof}

We now turn to the case $s>a$. First verify \eqref{eq:log}. Set $\eta_*(u)=\eta(e^u)$ and
$\eta_k^*(u)=\eta_*(u-k\log2)$. Since $F_k(e^u)=\eta_*(u)G(u+k\log2)$,
a smooth change of variables on a fixed compact interval gives
$\Sob{F_k}{s}\asymp\Sob{\eta_k^*G}{s}$. We have
\[
 \sum_k\Sob{\eta_k^*G}{s}^2\asymp\Sob{G}{s}^2.
\]
For integral $s$ use Leibniz's rule and finite overlap. For
$s=l+\sigma$, $l\in\Z_{\ge0}$ and $0<\sigma<1$, use the difference
quotient characterization on the derivatives of order $l$. The
cutoff differences satisfy
\[
 \sum_k|(\eta_k^*)^{(j)}(u)-(\eta_k^*)^{(j)}(v)|^2
 \lesssim_j\min\{1,|u-v|^2\},\qquad 0\le j\le l,
\]
and
\[
 \int_{\R}\frac{\min\{1,|t|^2\}}{|t|^{1+2\sigma}}\dd t<\infty.
\]
The other terms are bounded by finite overlap and
$\Sob{G^{(j)}}{\sigma}\lesssim\Sob{G}{s}$. Conversely, bounded overlap
at each pair $(u,v)$ gives, for every finite $I\subset\Z$,
\[
 \Sob{\sum_{k\in I}\eta_k^* G}{s}^2
 \lesssim\sum_{k\in I}\Sob{\eta_k^*G}{s}^2.
\]
If the right-hand series is finite, the partial sums converge in $H^s(\R)$
by completeness, and their limit is $G$ since $\sum_k\eta_k^*=1$.
This proves \eqref{eq:log}.

Define $P^{iu}$, $u\in\R$, to vanish on $\ker P$ and to act by $\lambda^{iu}$ on the
eigenspace of $\lambda>0$. Write $\cH=L^2(\R,\dd u)$ and, initially for finite spectral sums, set
\[
 \mathcal T_s f(x,u)=(1+|u|)^{-s}P^{iu}f(x).
\]
For estimates on individual imaginary powers see Sikora and Wright \cite{sw}.
Here we need an estimate with values in $\cH$.

\begin{prop}\label{pr:mellin}
Let $s>a$. Then $\mathcal T_s$ extends to a bounded operator from $L^2(M)$ to $L^2(M;\cH)$, and
\[
 \weak{\norm{\mathcal T_s f(x,\cdot)}{\cH}}\lesssim_s\Lp{f}{1}
 \qquad(f\in L^1(M)),
\]
\[
 \norm{\mathcal T_s f}{L^p(M;\cH)}\lesssim_{s,p}\Lp{f}{p}
 \qquad(1<p<\infty,\ f\in L^p(M)).
\]
\end{prop}

\begin{proof}
By the spectral theorem,
\[
 \norm{\mathcal T_s f}{L^2(M;\cH)}^2
 \le\Lp{f}{2}^2\int_\R(1+|u|)^{-2s}\dd u
 \lesssim_s\Lp{f}{2}^2.
\]
For dyadic $N\ge1$ let
\[
 I_N=\{u:N\le1+|u|<2N\},\qquad \cH_N=L^2(I_N,\dd u).
\]
For $\Lambda\in2^\Z$ let $K_{\Lambda,u}$ be the kernel of
$(P/\Lambda)^{iu}\eta(P/\Lambda)$. Since $\lambda_1>0$, only finitely many $\Lambda<1$ contribute.
Their kernels and first derivatives are uniformly bounded in $u$;
these scales are bounded from $L^1(M)$ to $L^\infty(M;\cH)$. For $\Lambda\ge1$ and $l=0,1$,
orthogonality and \eqref{eq:weyl} imply
\begin{equation}\label{eq:row}
 \sup_y\Lp{\nabla_y^l K_{\Lambda,u}(\cdot,y)}{2}\lesssim\Lambda^{n/2+l}.
\end{equation}
We also claim that for a fixed $C_0>32$, $u\in I_N$ and
$\Lambda d(x,y)>C_0N$,
\begin{equation}\label{eq:off}
 |\nabla_y^l K_{\Lambda,u}(x,y)|
 \lesssim_L\Lambda^{n+l}(1+\Lambda d(x,y))^{-L}
 \qquad(L>0).
\end{equation}

Indeed, let $p_u$ be the even extension of $v^{iu}\eta(v)$ from $v>0$.
For $|t|>8N$ and $v\in\supp p_u$,
\[
 |\partial_v(u\log|v|-tv)|\ge |t|/2.
\]
Higher derivatives of the phase are $O_j(|t|)$.
Repeated integration by parts gives
\[
 |\partial_t^j\wh p_u(t)|\lesssim_{j,B}(1+|t|)^{-B}
 \qquad(|t|>8N).
\]
Fix a pair $(x,y)$ and put $D_0=\Lambda d(x,y)>C_0N$.
Take a smooth even function $\beta$ vanishing on $[-1/4,1/4]$ and equal to
one for $|t|\ge1/2$. By finite propagation speed for $\cos(tP/\Lambda)$,
the kernel of $p_u(P/\Lambda)$ agrees near $(x,y)$ with that of
$p_{u,D_0}(P/\Lambda)$, where
\[
 p_{u,D_0}(v)=\frac1{2\pi}\int_\R
 \beta(t/D_0)\wh p_u(t)\cos(tv)\dd t.
\]
Hold $D_0$ fixed when differentiating in $y$. Integration by parts
in $t$ gives
\[
 |p_{u,D_0}(v)|\lesssim_{L,B}D_0^{-L}(1+|v|)^{-B}.
\]
By \eqref{eq:weyl} and Cauchy--Schwarz on dyadic spectral bands,
\[
 |\nabla_y^l K_{\Lambda,u}(x,y)|
 \lesssim D_0^{-L}\Lambda^{n+l}
 \left(1+\sum_{k\ge0}2^{-k(B-n-l)}\right).
\]
Choose $B>n+l$ to obtain \eqref{eq:off}.
On $d(x,y)\le C_0N/\Lambda$, Cauchy--Schwarz in $x$ and \eqref{eq:row}
give
\[
 \int_{d(x,y)\le C_0N/\Lambda}\norm{\nabla_y^l K_{\Lambda,\cdot}(x,y)}{\cH_N}
 \dd\mu(x)\lesssim
 (N/\Lambda)^{n/2}N^{1/2}\Lambda^{n/2+l}=\Lambda^l N^a.
\]
The integral over the complement satisfies the same bound by \eqref{eq:off}.
For $r=d(y,y')>0$ put
\[
 D_{\Lambda,N}(y,y')=\int_{d(x,y)>2r}
 \norm{K_{\Lambda,\cdot}(x,y)-K_{\Lambda,\cdot}(x,y')}{\cH_N}\dd\mu(x).
\]
It follows that
\[
 D_{\Lambda,N}(y,y')\lesssim
 \begin{cases}
 \Lambda rN^a,&\Lambda r\le1,\\
 N^a,&1<\Lambda r\le2C_0N,\\
 N^{1/2}(\Lambda r)^{-1},&\Lambda r>2C_0N.
 \end{cases}
\]
The three bounds follow respectively from the integrated gradient
estimate, the integrated kernel estimate at both points, and
\eqref{eq:off} with $L=n+1$ (since $d(x,y')>d(x,y)/2$).
Summing the three ranges yields, uniformly for $y\ne y'$,
\[
 \sum_{\Lambda\ge1}D_{\Lambda,N}(y,y')\lesssim N^a\log(2N).
\]

To justify summation, first restrict $N$ and $\Lambda$ to finite sets of
dyadic numbers. Denote by $\mathcal K(x,y)$ the $\cH$-valued kernel
\[
 \mathcal K(x,y)(u)=\sum_N\one_{I_N}(u)(1+|u|)^{-s}
              \sum_\Lambda\Lambda^{iu}K_{\Lambda,u}(x,y).
\]
The corresponding operators are uniformly bounded from $L^2(M)$ to $L^2(M;\cH)$ by finite overlap.
Multiplication by $\Lambda^{iu}$ is isometric on $\cH_N$, so
\begin{equation}\label{eq:hor}
 \sup_{y\ne y'}\int_{d(x,y)>2d(y,y')}
 \norm{\mathcal K(x,y)-\mathcal K(x,y')}{\cH}\dd\mu(x)
 \lesssim 1+\sum_N N^{a-s}\log(2N)<\infty.
\end{equation}
By symmetry of the spectral projections the same estimate holds with $x,y$
interchanged.

Let $T:L^2(M)\to L^2(M;\cH)$ denote one of the truncated operators.
For $f\in L^1(M)$ and $\alpha>\Lp{f}{1}/\mu(M)$, use the cubes from the proof
of Lemma~\ref{le:square} to write $f=g+\sum_Q b_Q$, where
$b_Q=(f-f_Q)\one_Q$ and $f_Q$ is the average of $f$ on $Q$. Then
$\Lp{g}{2}^2\lesssim\alpha\Lp{f}{1}$ and
$\sum_Q\Lp{b_Q}{1}\le2\Lp{f}{1}$.
The $L^2$ estimate handles $Tg$. Since $\int_Q b_Q\dd\mu=0$,
subtracting $\mathcal K(x,y_Q)$ in the integral over $Q$ and using
\eqref{eq:hor} gives
\[
 \int_{M\setminus\Omega_\alpha}\norm{\sum_Q Tb_Q(x)}{\cH}\dd\mu(x)
 \lesssim\sum_Q\Lp{b_Q}{1}.
\]
The case $0<\alpha\le\Lp{f}{1}/\mu(M)$ is immediate from $\mu(M)<\infty$.
Thus $\weak{\norm{Tf}{\cH}}\lesssim\Lp{f}{1}$ uniformly in the
truncations. Applying the same decomposition to the $\cH$-valued
input for $T^*:L^2(M;\cH)\to L^2(M)$ and using the transposed \eqref{eq:hor} gives
\[
 \weak{T^*H}\lesssim_s\norm{H}{L^1(M;\cH)}\qquad(H\in L^1(M;\cH)).
\]
Interpolation and duality give strong type
$(p,p)$, $1<p<\infty$. Letting the truncations tend to $\mathcal T_s$
on finite spectral sums, Fatou's lemma and density complete the proof.
\end{proof}

\begin{proof}[Proof of sufficiency in Theorem~\ref{th:global} for $s>a$]
Since $\ell^q\subset\ell^2$ for $1\le q\le2$, it suffices to treat $q=2$.
By \eqref{eq:log}, $G\in H^s(\R)$ and $\wh G\in L^1(\R)$.
For finite spectral sums, Mellin inversion and $F(0)=0$ give
\[
 F(P/R)f=\frac1{2\pi}\int_\R\wh G(u)R^{-iu}P^{iu}f\dd u.
\]
Cauchy--Schwarz in $u$ yields
\[
 \cM_m f(x)\lesssim |c|\HL f(x)+\Sob{G}{s}
 \norm{\mathcal T_s f(x,\cdot)}{\cH}.
\]
The desired estimates follow from Proposition~\ref{pr:mellin}.
\end{proof}

\begin{proof}[Extension to $L^1(M)$ and proof of Corollary~\ref{co:conv}]
Let $C_m$ denote the weak type bound on finite spectral sums.
By heat regularization and spectral truncation, these sums are dense
in $L^p(M)$, $1\le p<\infty$. For $f\in L^1(M)$ choose finite sums
$f_j$ with $\Lp{f_j-f}{1}\le2^{-3j}$. Then
\[
 \sum_{j\ge1}\mu\left\{x:\sup_{R>0}|T_{m,R}(f_{j+1}-f_j)(x)|>2^{-j}\right\}
 \lesssim C_m\sum_{j\ge1}2^{-2j}<\infty.
\]
By Borel--Cantelli, $T_{m,R}f_j(x)$ converges uniformly in $R>0$
for a.e. $x$ to a continuous function $T_{m,R}f(x)$.
The same argument for differences gives uniqueness a.e.; in particular,
\[
 \cM_m f(x)=\sup_{R\in\mathbb Q,\ R>0}|T_{m,R}f(x)|.
\]
Fatou's lemma extends the weak type estimate to $L^1(M)$.

For $f\in L^2(M)$, simultaneous approximation in $L^1(M)$ and $L^2(M)$
identifies this representative with the functional calculus at each
fixed $R$. For compactly supported symbols it agrees with the finite
kernel formula. The strong estimates pass to general $L^p(M)$ by
simultaneous approximation.
When $A_{a,1}(m)<\infty$ and $f\in L^\infty(M)$, Proposition~\ref{pr:ann}
gives
\[
 \sum_k\Lp{\sup_{R>0}|F_k(P/(2^kR))f|}{\infty}
 \lesssim A_{a,1}(m)\Lp{f}{\infty}.
\]
The series therefore converges absolutely and uniformly in $R$ a.e.
Uniqueness at rational radii and continuity identify its sum with
$T_{m,R}f-c\chi_0(P/R)f$. This gives the $L^\infty(M)$ bound;
interpolation supplies the remaining strong estimates.

Finally, $T_{m,R}g\to m(0)g$ uniformly as $R\to\infty$ for each finite spectral
sum $g$. Hence
\[
 \limsup_{R\to\infty}|T_{m,R}f(x)-m(0)f(x)|
 \le\cM_m(f-g)(x)+|m(0)|\,|f(x)-g(x)|.
\]
Thus, for $\eps>0$,
\[
 \mu\left\{x:\limsup_{R\to\infty}|T_{m,R}f(x)-m(0)f(x)|>\eps\right\}
 \lesssim\eps^{-1}(C_m+|m(0)|)\Lp{f-g}{1}.
\]
Let $g\to f$ in $L^1(M)$.
\end{proof}

\section{Sharpness of the Sobolev and summability conditions}\label{sec:sharp}

Fix $0\le\chi\in C_c^\infty((1,2))$, $\chi\not\equiv0$, and $y_0\in M$.
Choose $0<2d_0<\tau$ and write
\[
 D=d(x,y_0),\qquad \cA=\{x\in M:d_0\le D\le2d_0\}.
\]
In a kernel evaluated at time $D$, the time is treated as a parameter
before substituting $D=d(x,y_0)$. Taking $h=D/N$ and $\psi=\chi$ in
\eqref{eq:principal}, we obtain uniformly for $x\in\cA$ and $N\ge1$,
\begin{equation}\label{eq:lead}
 K_{e^{-iDP}\chi(DP/N)}(x,y_0)=N^a L(x)+O_{\cA}(N^{a-1}),\qquad
 L(x)=D^{-a}C(x,y_0)\int_0^\infty\chi(\rho)\rho^b\dd\rho.
\end{equation}
In particular,
\[
 \inf_{x\in\cA}|L(x)|>0,\qquad \arg L(x)=-\pi(n-1)/4\pmod{2\pi}.
\]

\begin{proof}[Necessity of $s\ge a$ in Theorems~\ref{th:compact} and~\ref{th:global}]
Let $m_N(v)=e^{-iNv}\chi(v)$. Translation on the Fourier side and finite
overlap give
\[
 \Sob{m_N}{s}+A_{s,q}(m_N)\lesssim_s N^s\qquad(1\le q\le\infty).
\]
For $x\in\cA$ take $R_x=N/D$, so that
$m_N(P/R_x)=e^{-iDP}\chi(DP/N)$.
Let $\zeta\in C_c^\infty((-4,4))$ be real and even and equal to one on $[-2,2]$.
The finite spectral sum
\[
 g_N(y)=K_{\zeta(d_0P/N)}(y,y_0)
\]
satisfies $\sup_{N\ge1}\Lp{g_N}{1}<\infty$ by \eqref{eq:cut}.
Whenever $\chi(D\lambda/N)\ne0$ we have $d_0\lambda/N\le2$, and hence
\[
 T_{m_N,R_x}g_N(x)=K_{e^{-iDP}\chi(DP/N)}(x,y_0).
\]
Since $\mu(\cA)>0$, \eqref{eq:lead} yields
\[
 \weak{\cM_{m_N}g_N}\gtrsim_M N^a,\qquad \Lp{g_N}{1}\lesssim1.
\]
Either uniform estimate requires $N^a\lesssim N^s$, hence $s\ge a$.
\end{proof}

\begin{proof}[Failure at $s=a$ for $q>1$ in Theorem~\ref{th:global}]
Put $N_j=16^j$ for $j\ge1$ and set
\begin{equation}\label{eq:example}
 m(v)=e^{-iv}\sum_{j\ge1}\frac{N_j^{-a}}{j}\chi(v/N_j).
\end{equation}
This bounded smooth function vanishes near zero and has unbounded support.
Only indices with $2^k\asymp N_j$ contribute to $\eta(v)m(2^kv)$.
For such indices the derivatives of $\eta(v)\chi(2^kv/N_j)$ of each
fixed order are bounded independently of $j,k$. Consequently,
\[
 \Sob{\eta(\cdot)m(2^k\,\cdot)}{a}
 \lesssim\sum_{j:\,2^k\asymp N_j}\frac{N_j^{-a}}{j}(1+2^k)^a
 \lesssim\sum_{j:\,2^k\asymp N_j}\frac1j.
\]
Each $j$ occurs for a bounded number of $k$, so $A_{a,q}(m)<\infty$
simultaneously for all $1<q\le\infty$.

For the first $K$ bands use $f_K=g_{N_K}$ and take $R_x=1/D$ throughout
$\cA$. All terms of \eqref{eq:example} now have the same wave factor
$e^{-iDP}$. If $\chi(D\lambda/N_j)\ne0$, then
\[
 \frac{N_j}{2d_0}<\lambda<\frac{2N_j}{d_0}.
\]
It follows that $\zeta(d_0\lambda/N_K)$ equals one for $j\le K$ and
zero for $j>K$. By \eqref{eq:lead},
\begin{align*}
 T_{m,R_x}f_K(x)
 &=\sum_{j=1}^K\frac{N_j^{-a}}{j}
           K_{e^{-iDP}\chi(DP/N_j)}(x,y_0)\\
 &=L(x)\sum_{j=1}^K\frac1j+
 O_{\cA}\left(\sum_{j\ge1}\frac1{jN_j}\right).
\end{align*}
Hence, for large $K$,
\[
 \inf_{x\in\cA}\cM_m f_K(x)\gtrsim_{\cA}\log K,\qquad
 \sup_K\Lp{f_K}{1}<\infty.
\]
The symbol in \eqref{eq:example} is independent of $M$.
Since $f_K$ is real, $\operatorname{Re}(e^{i\pi(n-1)/4}m)$ also gives
a real counterexample.
\end{proof}

\begin{proof}[Proof of Corollary~\ref{co:bands}]
H\"older's inequality gives $A_{a,1}(m)\le K^{1-1/q}A_{a,q}(m)$ under the
hypotheses of the corollary. The upper bound follows from Theorem~\ref{th:global}.
For the reverse bound use
\[
 m^{(J)}(v)=e^{-iv}\sum_{j=1}^J N_j^{-a}\chi(v/N_j).
\]
At most $C J$ dyadic pieces are nonzero, with $C$ independent of $J$, and
$A_{a,q}(m^{(J)})\lesssim J^{1/q}$. The preceding computation gives
$T_{m^{(J)},R_x}f_J(x)=JL(x)+O_{\cA}(1)$ on $\cA$.
Choosing $J=\lfloor K/C\rfloor$ proves $C_{K,q}\gtrsim K^{1-1/q}$.
\end{proof}

\begin{rem}
For $1/2<s<a$ and each fixed $M$, there is a single $m\in H^s(\R)$
supported in $[1/2,2]$ for which $\cM_m$ fails to be of weak type $(1,1)$.
Indeed, on the Banach space $X=\{m\in H^s(\R):\supp m\subset[1/2,2]\}$ put
\[
 B(m)=\sup_{\Lp{f}{1}\le1}\weak{\cM_m f}.
\]
Convergence in $X$ implies uniform convergence, hence convergence of
$T_{m,R}f(x)$ for fixed $f,R,x$. Taking the supremum over $R$ and applying
Fatou's lemma to strict superlevel sets gives lower semicontinuity of $B$.
If $B$ were finite everywhere, the Baire category theorem applied to
$X=\bigcup_{\nu\ge1}\{B\le\nu\}$ would bound $B$ on some ball.
The weak $L^1$ quasi-triangle inequality applied to differences then gives
a bound on a ball about zero. Homogeneity would imply \eqref{eq:compact}
on $X$, contrary to the example $m_N$.
\end{rem}

\begin{rem}
For $q=\infty$ even arbitrarily high local regularity need not suffice.
We give a torus version of the construction in \cite{cghs}.
On $\T^n=(\R/2\pi\Z)^n$ take $\phi\in C_c^\infty((3/4,5/4))$ with
$\phi(1)=1$. Concatenate all finite words in $\{1,-1,i,-i\}$ to form
a sequence $(b_j)_{j\ge1}$ and put
\[
 m(v)=\sum_{j\ge1} b_j\phi(2^{-j}v),\qquad
 f_K(x)=\sum_{k=1}^K e^{i2^kx_1}.
\]
Finite overlap gives $\sup_{t>0}\Sob{\eta(\cdot)m(t\,\cdot)}{s}<\infty$
for every $s\ge0$. At $R=2^{-\ell}$, $\ell\ge0$ an integer,
\[
 T_{m,R}f_K(x)=\sum_{k=1}^K b_{\ell+k}e^{i2^kx_1}.
\]
For each $x$ one can choose a word of length $K$ making every summand
have real part at least $1/\sqrt2$. Thus $\cM_m f_K\ge K/\sqrt2$ everywhere,
while orthogonality gives $\norm{f_K}{L^1(\T^n)}\lesssim\sqrt K$.
\end{rem}
\section*{Declaration of AI use}
During the preparation of this manuscript, the authors used ChatGPT to assist with mathematical computations, checking of parts of the proofs, and language editing. The authors take full responsibility for the mathematical arguments and the final content of the manuscript. 

\section*{Acknowledgments}
J. Chen and D. Fan were partially supported by the National Natural Science Foundation of China under Grant No. 12571109 (J. Chen and D. Fan) and Grant No. 12371105 (D. Fan). Additional support was provided  by the National Key R\&D Program of China under Grant No. 2022YFA1005703. 

\end{document}